\documentclass[11pt,a4paper]{article}
\usepackage[T1]{fontenc}
\usepackage{lmodern}
\usepackage{microtype,needspace}
\usepackage[a4paper,hmargin=27mm,top=25mm,bottom=26mm]{geometry}
\usepackage{amsmath,amssymb,amsthm}
\usepackage{graphicx}
\usepackage[font=small]{caption}
\usepackage[hidelinks,bookmarksnumbered]{hyperref}
\hypersetup{pdftitle={A characterization of avoidable digraphs},
  pdfauthor={},
  pdfsubject={Avoidability and height functions in digraphs},
  pdfkeywords={digraph, minimum out-degree, avoidability,
    height function, oriented cycle}}

\newtheorem{theorem}{Theorem}[section]
\newtheorem{citedtheorem}{Theorem}

\newtheorem{lemma}[theorem]{Lemma}
\numberwithin{equation}{section}

\newcommand{\authormail}[1]{\mbox{\href{mailto:#1}{\nolinkurl{#1}}}}
\newcommand{\frontlabel}[1]{\par\addvspace{.6\baselineskip}\small\noindent
  \hspace*{1.35em}\textbf{#1.}\enspace\ignorespaces}
\renewenvironment{abstract}{\frontlabel{Abstract}}{\par}
\newenvironment{keywords}{\frontlabel{Key words}}{\par}
\makeatletter
\renewcommand{\@maketitle}{\begin{center}
  {\large\bfseries\@title\par}
  \ifx\@author\@empty\else\vspace{.7\baselineskip}
    {\normalsize\scshape\@author\par}\fi
  \end{center}\vspace{.4\baselineskip}}
\makeatother

\title{A characterization of avoidable digraphs}
\author{%
  Hui Lei\thanks{School of Statistics and Data Science, LPMC and KLMDASR,
    Nankai University. {\tt hlei@nankai.edu.cn}.
   Funded by the National Natural Science Foundation of China
    (Nos.\,12431013).}
  \hspace{2mm}
  Xiaoyi Wang\thanks{School of Mathematical Sciences and LPMC,
    Nankai University. {\tt xyw@mail.nankai.edu.cn}.}
    \hspace{2mm}
  Zhijun Xu\thanks{School of Mathematical Sciences and LPMC,
    Nankai University. {\tt zhj\_xu@mail.nankai.edu.cn}.} 
    \hspace{2mm}
  Zhenyu Yang\thanks{School of Statistics and Data Science, LPMC and KLMDASR,
    Nankai University. {\tt yangzhenyu@mail.nankai.edu.cn}.}
    }
\date{}

\begin{document}
\setlength{\abovedisplayskip}{8pt plus 3pt minus 3pt}
\setlength{\belowdisplayskip}{8pt plus 3pt minus 3pt}
\maketitle

\begin{abstract}
A digraph $F$ is avoidable if, for every positive integer $k$, every digraph of sufficiently large minimum out-degree contains an $F$-free subdigraph of minimum out-degree at least $k$. A height function on a digraph is an integer-valued function that increases by one along every arc. In an earlier paper, we proved that every digraph admitting a height function is unavoidable. In this paper, we prove the converse, thereby giving a complete characterization of avoidable digraphs. This settles a conjecture of Christoph, Janzer, Petrova and Steiner on orientations of odd cycles and resolves their more general problem of characterizing avoidable digraphs.
\end{abstract}


\section{Introduction}

Throughout this paper, all graphs and digraphs are finite and
loopless, with at most one edge between any two vertices in a
graph and at most one arc in each direction between any two
vertices in a digraph. For a digraph \(D\) and a vertex
\(v\in V(D)\), let \(d_D^+(v)\) denote the out-degree of \(v\)
in \(D\) and \(\delta^+(D)\) the minimum out-degree of \(D\).
A graph (respectively, digraph) is \(F\)-free if it contains
no subgraph (respectively, subdigraph) isomorphic to \(F\).

Thomassen's girth conjecture~\cite[p.~132]{Thomassen83} asserts that, for all positive integers \(g,k\), every graph
of sufficiently large average degree contains a subgraph of
average degree at least \(k\) and girth at least \(g\).
K\"uhn and Osthus~\cite[Theorem~1 and Proposition~3]{KO} proved
the conjecture for \(g=6\). Christoph, Janzer, Petrova and Steiner~\cite{CJPS} reformulated
Thomassen's conjecture in terms of avoidability.
A graph \(F\) is \emph{avoidable} if, for every positive integer
\(k\), every nonempty graph of sufficiently large minimum degree
has a nonempty \(F\)-free subgraph of minimum degree at least \(k\).
In this terminology, Thomassen's conjecture asserts that every
graph containing a cycle is avoidable.

For digraphs, a reduction to bipartite subdigraphs is impossible: Thomassen~\cite{Thomassen85} constructed digraphs of
arbitrarily large minimum out-degree in which every directed
cycle has odd length.
Dellamonica, Koubek, Martin and R\"odl~\cite{DKMR} studied
a directed analogue of Thomassen's conjecture and proved that
all directed cycles of bounded length can be avoided simultaneously.
Christoph, Janzer, Petrova and Steiner~\cite{CJPS}
extended the notion of avoidability to digraphs by replacing
minimum degree with minimum out-degree throughout the definition.
A digraph that is not avoidable is called \emph{unavoidable}.
Christoph, Janzer, Petrova and Steiner~\cite{CJPS} proved that all
orientations of \(C_3\) and \(C_5\) are avoidable, whereas oriented
forests and complete bipartite graphs directed from one part to
the other are unavoidable. They conjectured that every orientation
of an odd cycle is avoidable~\cite[Conjecture~6.1]{CJPS}.

They also related the unavoidability of digraphs to the
existence of height functions.
A \emph{height function} on a digraph \(F\) is a map
\(h\colon V(F)\to\mathbb Z\) such that
\[
 h(v)=h(u)+1\qquad\text{for every arc }u\to v.
\]
Observing that all the unavoidable digraphs mentioned above
admit height functions, they asked whether every digraph
admitting a height function is unavoidable.
In~\cite[Theorem~1.2]{LWXY}, we proved that an orientation of
\(C_4\) is avoidable if and only if it admits no height function.
We also answered their question affirmatively by proving the
following theorem.

\begin{citedtheorem}[{\cite[Theorem~1.1]{LWXY}}]
\label{thm:height-unavoidable}
Every digraph admitting a height function is unavoidable.
\end{citedtheorem}

In this paper, we prove the converse of
Theorem~\ref{thm:height-unavoidable}, thereby resolving the
characterization problem posed in~\cite[Section~6]{CJPS}.

\begin{theorem}\label{thm:main}
A digraph is avoidable if and only if it admits no height function.
\end{theorem}

Since no orientation of an odd cycle admits a height function,
Theorem~\ref{thm:main} settles the conjecture of Christoph,
Janzer, Petrova and Steiner~\cite[Conjecture~6.1]{CJPS}.

By a \emph{cycle} we mean an orientation of an undirected cycle
of length at least three, or a \emph{digon}, consisting of two
opposite arcs. Relative to a traversal, an arc is \emph{forward}
if it points in the direction of traversal, and \emph{backward}
otherwise. A digon is traversed along its two arcs and has length
two. A cycle is \emph{balanced} if its numbers of forward and
backward arcs are equal.
A digraph admits a height function exactly when all its cycles
are balanced; see Hell and
Rafiey~\cite[Section~3]{HellRafiey2012}.
It therefore suffices to show that every unbalanced cycle is
avoidable. In fact, we prove the following stronger result.

\begin{theorem}\label{thm:short}
For all positive integers \(g,k\), every nonempty digraph of
sufficiently large minimum out-degree has a spanning subdigraph
\(H\) with \(\delta^+(H)\ge k\) in which every cycle of length
at most \(g\) is balanced.
\end{theorem}

\begin{proof}[Proof of Theorem~\ref{thm:main}]
If \(F\) has no height function, choose an unbalanced cycle of
length \(g\) in \(F\). For every \(k\), Theorem~\ref{thm:short}
provides, in every nonempty digraph of sufficiently large minimum
out-degree, a spanning subdigraph of minimum out-degree at least
\(k\) containing no such cycle, and hence no copy of \(F\).
Thus \(F\) is avoidable. The other direction follows from
Theorem~\ref{thm:height-unavoidable}.
\end{proof}

The proof in Section~\ref{sec:proof} first removes short directed
cycles. A single induction then constructs color vectors with
pairwise distinct coordinates at each vertex and a shift identity
along each retained arc. The construction uses successive choices
of a most frequent color, as in Christoph, Janzer, Petrova and
Steiner~\cite[Lemma~4.2]{CJPS}.
Following the coordinate identities around a short cycle forces
its numbers of forward and backward arcs to agree.

\section{Proof of Theorem~\ref*{thm:short}}\label{sec:proof}

Write \([r]=\{1,\ldots,r\}\). A coloring is a map to a finite set.
A \emph{directed walk} of length \(j\) consists of \(j\) successive
arcs, with repetitions allowed; it is \emph{closed} if its ends
coincide. A digraph is \emph{acyclic} if it has no directed cycle.
Auxiliary digraphs may have parallel arcs, counted with multiplicity
in out-degrees and color frequencies.

Alon~\cite[Lemma~1]{Alon} proved that every digraph admits a
three-coloring in which at least one third of the outgoing arcs
at each vertex have differently colored ends.
Kreutzer, Oum, Seymour, van der Zypen and
Wood~\cite[Theorem~1]{KOSZW} proved that every digraph admits
a majority four-coloring, that is, a four-coloring in which
at least half of the outgoing arcs at each vertex have
differently colored ends.
Their proof uses two binary colorings.
We adapt this idea in the following lemma to control which
retained arcs have equally colored ends.

\begin{lemma}\label{lem:four}
Let \(G\) be a digraph, possibly with parallel arcs, and let
\(U\subseteq V(G)\) be such that \(G-U\) is acyclic. Suppose
\(\lambda\colon V(G)\to\mathbb Z\) satisfies
\begin{equation}\label{eq:labels}
 \lambda(x)\ne\lambda(y)\quad\Longleftrightarrow\quad x\in U
\end{equation}
for every arc \(x\to y\). Then \(G\) has a spanning subdigraph
\(H\) with \(d_H^+(x)\ge d_G^+(x)/4\) at every vertex, and a
four-coloring \(f\) such that every arc \(x\to y\) of \(H\) satisfies
\[
 f(x)\ne f(y)\quad\Longleftrightarrow\quad x\in U.
\]
\end{lemma}

\begin{proof}
Choices below are arbitrary when there are no relevant outgoing arcs.
Order the vertices with \(U\) first and every arc of \(G-U\)
pointing to an earlier vertex. Assign signs \(\eta(x)\in\{-1,1\}\)
in this order. At \(x\in U\), choose the sign so that at least half
its outgoing arcs satisfy
\begin{equation}\label{eq:direction}
 \eta(x)\bigl(\lambda(y)-\lambda(x)\bigr)>0,
\end{equation}
and retain these arcs. This is possible because their label
differences are nonzero. At \(x\notin U\), choose the most frequent
sign among the heads of its outgoing arcs, which have already
been assigned signs, and retain the arcs to heads of that sign.
Thus at least half the outgoing arcs survive at every vertex.

Now order the vertices by decreasing \(\eta(x)\lambda(x)\), breaking
ties by the previous order. Every retained arc whose ends have
the same sign points to an earlier vertex: at a tail in \(U\),
\eqref{eq:direction} strictly increases \(\eta\lambda\); at any
other tail, \eqref{eq:labels} gives equal values and the previous
order applies.

In this new order assign a bit \(b(x)\) to each vertex. Among the
retained outgoing arcs whose ends have the same sign, take a most
frequent bit at their heads. Give \(x\) the opposite bit if
\(x\in U\), and the same bit otherwise, and retain the arcs to
heads with that most frequent bit. Also keep every previously retained arc whose ends have
opposite signs. At least half the previously retained outgoing
arcs survive, so the resulting spanning subdigraph \(H\) satisfies
\(d_H^+(x)\ge d_G^+(x)/4\).

The pairs \(f(x)=(\eta(x),b(x))\) give four colors. On a retained
arc with equal signs the bits differ exactly when its tail is
in \(U\). Every retained arc with opposite signs has its tail
in \(U\), by the first step. Hence \(f\) has the required property.
\end{proof}

\begin{lemma}\label{lem:walks}
For every positive integer \(s\), there is a positive integer \(q_s\)
depending only on \(s\) with the following property. For every positive
integer \(k\), every nonempty digraph \(D\), possibly with parallel arcs,
of sufficiently large minimum out-degree in terms of \(s,k\), and with
no closed directed walk of positive length less than \(s\), has a
spanning subdigraph \(H\) with \(\delta^+(H)\ge k\) and a map
\[
 \Phi\colon V(D)\to[q_s]^s,\qquad
 \Phi(v)=(\varphi_0(v),\ldots,\varphi_{s-1}(v)),
\]
such that the coordinates of \(\Phi(v)\) are pairwise distinct
for every \(v\in V(D)\) and every arc \(u\to v\) of \(H\) satisfies
\begin{equation}\label{eq:shift}
 \varphi_j(u)=\varphi_{j-1}(v)\qquad(1\le j<s).
\end{equation}
\end{lemma}

\begin{proof}
For \(s=1\) and \(\delta^+(D)\ge k\), take \(q_1=1\),
\(H=D\), and \(\Phi(v)=(1)\) for every \(v\in V(D)\).
Assume the assertion for \(s\), and write \(q=q_s\).
We first establish the following claim.

\emph{Claim.} For every positive integer \(t\), let \(G\) be a nonempty
digraph, possibly with parallel arcs, of sufficiently large
minimum out-degree in terms of \(s,t\), with a partition
\(V_0,\ldots,V_{s-1}\) such that every arc from \(V_j\) goes to
\(V_{j+1}\), with subscripts modulo \(s\).
If \(G\) has no closed directed walk of length \(s\), it has a
spanning subdigraph of minimum out-degree at least \(t\) and a
four-coloring \(\psi\) such that
\[
 \psi(u)\ne\psi(v)\quad\Longleftrightarrow\quad u\in V_0
\]
on every retained arc \(u\to v\).

\begin{proof}[Proof of the claim]

For \(s=1\), give the vertices distinct integer labels and apply
Lemma~\ref{lem:four} with \(U=V(G)\); the assertion holds when
\(\delta^+(G)\ge4t\).
For \(s\ge2\), put \(U=V_0\), and at each \(u\in U\) retain
\(4t\) outgoing arcs, numbered \(1,\ldots,4t\), with heads \(z_i(u)\).
Keep these numbered arcs throughout the following \(4t\) operations.
At operation \(i\), temporarily remove \(U\), replacing each arc
\(p\to u\) entering \(U\) by a separate arc \(p\to z_i(u)\), and
leave the other arcs unchanged. Parallel arcs remain distinct,
so every vertex outside \(U\) retains exactly its current out-degree.
The auxiliary graph has cyclic classes \(V_1,\ldots,V_{s-1}\).
A closed directed walk of positive length less than \(s\) would
have length \(s-1\) and use exactly one replaced arc; expanding
that arc would give a forbidden length-\(s\) closed walk in \(G\).

Apply the induction hypothesis to this auxiliary graph, obtaining
a spanning subdigraph and a map
\[
 F_i\colon V(G)\setminus U\to[q]^s,\qquad
 F_i(v)=(f_{i,0}(v),\ldots,f_{i,s-1}(v)).
\]
The coordinates of \(F_i(v)\) are pairwise distinct at each vertex,
and \(f_{i,j}(x)=f_{i,j-1}(y)\) for every retained auxiliary arc
\(x\to y\) and every \(1\le j<s\).
Restore the original heads of the retained arcs and all numbered
arcs from \(U\). Thus only arcs with tails outside \(U\) are deleted.
Each operation can retain any prescribed minimum out-degree outside
\(U\), provided the preceding out-degrees are sufficiently large.
Choose these bounds backwards from \(4t\) after the last operation.
There are only \(4t\) operations, so their required initial bound
depends only on \(s,t\).

On the remaining graph, define, for \(1\le i\le4t\),
\[
 B_i(v)=
 \begin{cases}
  f_{i,0}(z_i(v)),&v\in U,\\
  f_{i,s-j}(v),&v\in V_j,\quad1\le j<s,
 \end{cases}
 \qquad
 B(v)=(B_1(v),\ldots,B_{4t}(v)).
\]
For every remaining arc \(v\to w\) with \(v\in V_j\),
where \(1\le j\le s-2\), the arc identities give
\[
 B_i(v)=f_{i,s-j}(v)=f_{i,s-j-1}(w)=B_i(w).
\]
For a remaining arc \(p\to u\)
entering \(U\), its retained auxiliary arc gives
\[
 B_i(p)=f_{i,1}(p)=f_{i,0}(z_i(u))=B_i(u).
\]
These statements hold for every \(i\), since the original arc sets
were nested. On the \(i\)th numbered arc \(u\to x=z_i(u)\), however,
\[
 B_i(u)=f_{i,0}(x)\ne f_{i,s-1}(x)=B_i(x).
\]
Thus an arc changes \(B\) exactly when its tail belongs to \(U\);
see Figure~\ref{fig:direct-coordinates}(c).
Give each vertex the lexicographic rank of its vector as an integer
label. The remaining graph has minimum out-degree at least \(4t\),
and deleting \(U\) makes it acyclic. Applying Lemma~\ref{lem:four} completes the proof.
\end{proof}

\begin{figure}[tbp]
 \centering
 \includegraphics[width=\linewidth]{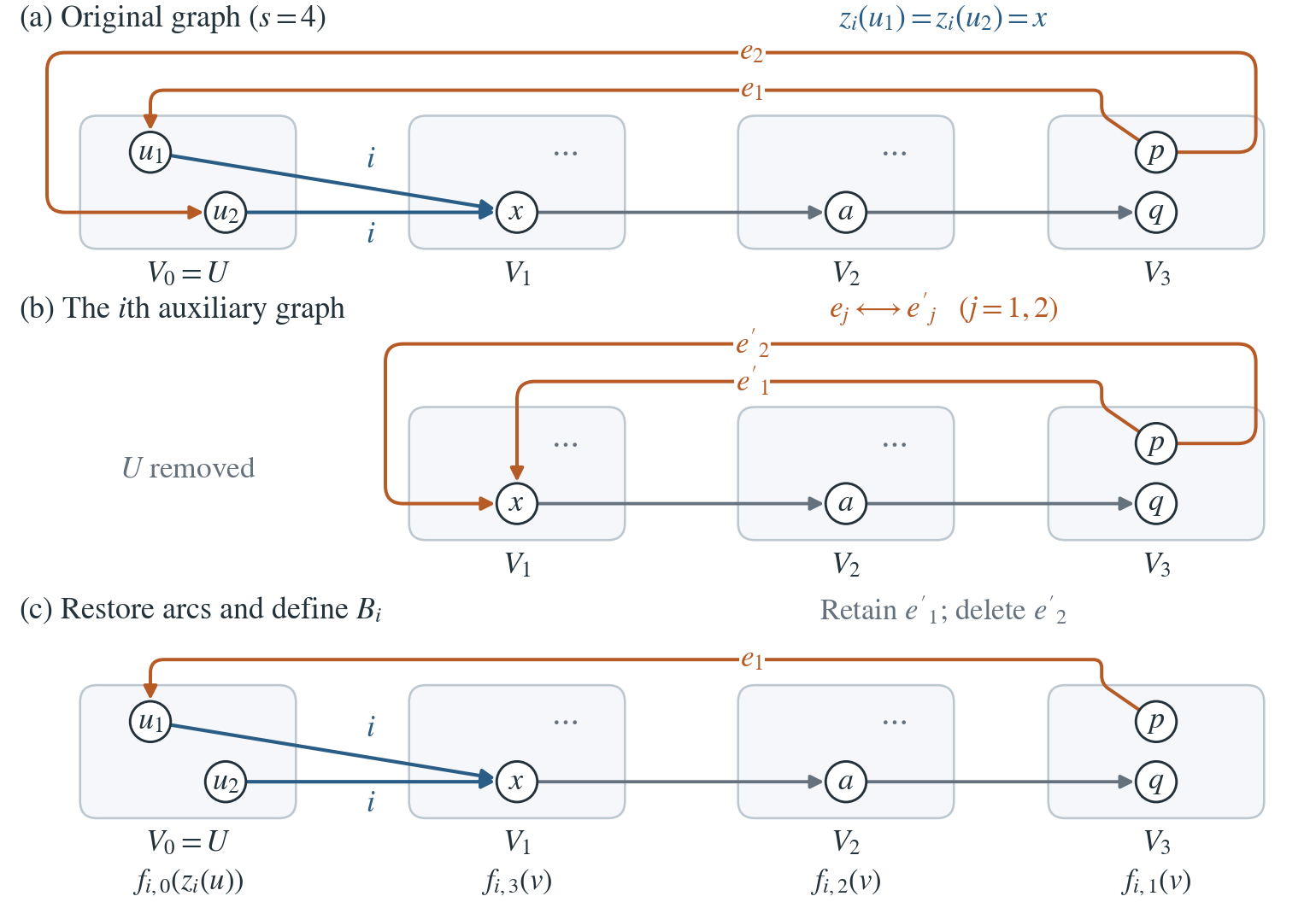}
 \caption{The auxiliary construction in Lemma~\ref{lem:walks},
shown for \(s=4\). Only some arcs are drawn, and \(p\ne q\).
(a) The numbered arcs satisfy \(z_i(u_1)=z_i(u_2)=x\).
(b) Removing \(U\) replaces \(e_1,e_2\) by distinct parallel arcs
\(e'_1,e'_2\); the other displayed arcs are unchanged.
(c) If the chosen auxiliary subdigraph retains \(e'_1\) and deletes
\(e'_2\), restore \(e_1\) and all numbered arcs from \(U\).
The formulas below the vertex classes give the corresponding
values of \(B_i\).}
 \label{fig:direct-coordinates}
\end{figure}

We now prove the assertion for \(s+1\). Put
\[
 M=4q^s,\qquad t=M^s k,
\]
and choose an integer \(a\), depending only on \(s,t\), so that
the claim applies with target minimum out-degree \(t\).
For a digraph \(D\) as in the assertion for \(s+1\),
the induction hypothesis gives, when its minimum out-degree is
sufficiently large, a spanning \(K\) with
\(\delta^+(K)\ge a+2t-1\) and a map
\(\Phi\colon V(D)\to[q]^s\) satisfying the assertion for \(s\).
Let \(P\) be the spanning subdigraph of \(K\) consisting
of precisely those arcs \(u\to v\) for which
\(\varphi_{s-1}(v)=\varphi_0(u)\). On these arcs, \(\Phi(v)\) is
the left cyclic rotation of \(\Phi(u)\).
A length-\(s\) directed walk \(w_0,\ldots,w_s\) in \(K\) with
\(\Phi(w_0)=\Phi(w_s)\) lies in \(P\), since
\[
 \varphi_0(w_i)=\varphi_i(w_0)=\varphi_i(w_s)
              =\varphi_{s-1}(w_{i+1})\qquad(0\le i<s).
\]
The first and last equalities follow from~\eqref{eq:shift} along
the first \(i\) and last \(s-i-1\) arcs, respectively.
Let \(V_j\) consist of vertices whose least coordinate has position
\(-j\) modulo \(s\), numbering positions from zero.
Then every arc of \(P\) goes from \(V_j\) to \(V_{j+1}\).

Repeatedly delete vertices of current out-degree less than \(a\)
from \(P\), leaving \(S\). If \(S\ne\varnothing\), apply the claim
to \(P[S]\), which has minimum out-degree at least \(a\) and no
closed directed walk of length \(s\). Obtain a spanning \(R\)
of minimum out-degree at least \(t\), with the four-coloring \(\psi\)
in the claim. If \(S=\varnothing\), take \(R\) empty.
In deletion order, color the deleted vertices with \(1,2\).
At a vertex \(v\), retain at least half its \(P\)-arcs to earlier
deleted vertices, choosing \(\psi(v)\) so their ends differ in
color exactly when \(v\in V_0\).
If there are no such arcs, either color may be chosen.
Let \(H\) retain these arcs, the arcs of \(R\), and all arcs of
\(K\) outside \(P\). Vertices in \(S\) have out-degree at least
\(t\) in \(R\). At its deletion, any other vertex \(v\) had at
most \(a-1\) \(P\)-arcs to later vertices or \(S\), so
\[
 d_H^+(v)\ge\tfrac12\bigl(d_K^+(v)-a+1\bigr)\ge t.
\]
Every retained \(P\)-arc changes \(\psi\) exactly when its tail
lies in \(V_0\).

Set \(c(v)=(\Phi(v),\psi(v))\), using at most \(M\) colors.
For a directed walk \(w_0,\ldots,w_r\) in \(H\) with \(1\le r<s\),
\[
 \varphi_0(w_r)=\varphi_r(w_0)\ne\varphi_0(w_0).
\]
A length-\(s\) walk with equal end vectors lies in \(P\), where
exactly one of its arc tails belongs to \(V_0\); hence \(\psi\)
changes exactly once. Thus \(c\) separates the ends of all
directed walks of positive length at most \(s\).

Relabel the colors in \([M]\) and put \(c_0=c\).
For \(j=1,\ldots,s\), at each vertex \(u\) choose a most frequent
\(c_{j-1}\)-color among the heads of its remaining outgoing arcs,
call it \(c_j(u)\), and retain those arcs.
Each step retains at least a fraction \(1/M\), so the final
spanning subdigraph has minimum out-degree at least \(t/M^s=k\).
Every retained arc \(u\to v\) satisfies
\(c_j(u)=c_{j-1}(v)\) for \(1\le j\le s\).
Define
\[
 \Phi'\colon V(D)\to[M]^{s+1},\qquad
 \Phi'(v)=(c_0(v),\ldots,c_s(v)).
\]
For each vertex \(v\), choose a directed walk \(v=v_0,\ldots,v_s\)
in the final subdigraph, which is possible since its minimum
out-degree is positive. The identities above give \(c_j(v)=c(v_j)\)
for \(0\le j\le s\). Since \(c\) separates the ends of every
nontrivial subwalk of this walk, the coordinates of \(\Phi'(v)\)
are pairwise distinct. Thus \(\Phi'\) proves the assertion for
\(s+1\) with \(q_{s+1}=M\), which depends only on \(s\).
\end{proof}

We also use the following directed girth theorem.

\begin{citedtheorem}[{Dellamonica, Koubek, Martin and
R\"odl~\cite{DKMR}}]\label{thm:directed-girth}
For all positive integers \(g,k\), there is an integer \(d\) such that
every nonempty digraph of minimum out-degree at least \(d\)
contains a nonempty subdigraph of minimum out-degree at least \(k\)
with no directed cycle of length at most \(g\).
\end{citedtheorem}

\begin{proof}[Proof of Theorem~\ref{thm:short}]
The case \(g=1\) is immediate since digraphs are loopless.
Assume \(g\ge2\), and let \(r\) be a sufficient minimum out-degree
for Lemma~\ref{lem:walks} with \(s=g\) and target \(k\).
Choose \(d\) as in Theorem~\ref{thm:directed-girth}
with parameters \(g,r\).

Suppose \(\delta^+(D)\ge d+r-1\), and choose such a subdigraph \(J\)
with as many vertices as possible. No vertex outside \(J\) has
\(r\) out-neighbors in \(J\), since it could be added with \(r\)
arcs to \(J\) without creating a directed cycle. If vertices
remain outside \(J\), their induced subdigraph has minimum
out-degree at least \(d\); applying the same theorem there and
taking the disjoint union enlarges \(J\), a contradiction.
Thus \(J\) is spanning. It has no closed directed walk of positive
length at most \(g\), since every such walk contains a directed cycle.

Apply Lemma~\ref{lem:walks} to \(J\) with \(s=g\). We obtain a
spanning subdigraph \(H\) with \(\delta^+(H)\ge k\) and a map
\(\Phi\colon V(J)\to[q_g]^g\) satisfying~\eqref{eq:shift}.
The coordinates of \(\Phi(v)\) are pairwise distinct for every
\(v\in V(J)\).
Let \(C\) be a cycle of length at most \(g\) in \(H\).
Since it is not directed, its traversal has \(p\ge1\) forward
arcs and \(q\ge1\) backward arcs. Start at a vertex \(v\) so that
the first arc is backward, with coordinate index \(p-1\).
Decrease the index by one on each forward arc and increase it
by one on each backward arc. Every nonempty initial segment
contains a backward arc, so the index always lies between
\(p-1-p+1=0\) and \(p-1+q=|C|-1\le g-1\).
On each arc the larger index belongs to its tail, so
\eqref{eq:shift} applies at every step. Returning to \(v\) gives
\[
 \varphi_{p-1}(v)=\varphi_{q-1}(v).
\]
The coordinates of \(\Phi(v)\) are pairwise distinct, so \(p=q\) and \(C\) is balanced.
\end{proof}

\par\addvspace{\baselineskip}
\noindent\textbf{Declaration of AI use.} ChatGPT was used by the authors over the past several months to test their ideas and to assist with drawing figures and writing. All AI-assisted outputs, including text and figures, were independently checked, verified, and simplified by the authors, who assume full responsibility for the content of this work.

\end{document}